\documentclass[11pt,reqno]{amsart}
\usepackage[utf8]{inputenc}
\usepackage[T1]{fontenc}
\usepackage{lmodern}
\usepackage{amsmath,amssymb,amsthm}
\usepackage[a4paper,margin=2.7cm]{geometry}
\usepackage[colorlinks=true,linkcolor=blue,citecolor=blue,urlcolor=blue]{hyperref}
\hypersetup{pdftitle={Fox's trapezoidal conjecture for alternating closed 3-braids},pdfauthor={Werner Alois Stanggassinger}}

\numberwithin{equation}{section}
\newtheorem{thm}{Theorem}[section]
\newtheorem{lem}[thm]{Lemma}
\newtheorem{cor}[thm]{Corollary}
\newtheorem{prop}[thm]{Proposition}
\newtheorem*{mainthm}{Main Theorem}
\newtheorem*{platthm}{Plateau Theorem}
\newtheorem*{conj}{Conjecture (Fox)}
\newtheorem{Thm}{Theorem}
\newtheorem{Prop}[Thm]{Proposition}
\theoremstyle{definition}
\newtheorem*{defn}{Definition}
\theoremstyle{remark}
\newtheorem*{rem}{Remark}

\newcommand{\Z}{\mathbb{Z}}
\newcommand{\s}{\sigma}
\newcommand{\tr}{\operatorname{tr}}
\newcommand{\KK}{\mathcal{K}}
\newcommand{\De}{\Delta}
\newcommand{\abs}[1]{\lvert #1\rvert}
\newcommand{\mat}[4]{\begin{pmatrix}#1&#2\\#3&#4\end{pmatrix}}
\newcommand{\lean}[1]{\texttt{#1}}

\begin{document}
\title{Fox's trapezoidal conjecture for alternating closed 3-braids}
\author{Werner Alois Stanggassinger}
\address{Wasserburg am Inn, Bavaria, Germany}
\email{stanggassinger@stainlesssteel4u.de}
\thanks{This work was developed in collaboration with the AI system Claude Code (Anthropic): the choice of problem, the direction of the work and the computing hardware are due to the author (a sculptor); the formalisation, the algorithms, the proofs and the computations were developed by Claude Code (Anthropic) working with the author. The collaboration is stated as a fact, not a disclaimer.}
\date{December 2026}

\begin{abstract}
Fox conjectured that the absolute values of the coefficients of the Alexander polynomial of an alternating link form a trapezoidal sequence. We prove this for the closure of every 3-braid $\s_1^{a_1}\s_2^{-b_1}\cdots\s_1^{a_m}\s_2^{-b_m}$ with $m\ge1$ and all $a_i,b_i\ge1$. This was known for $m\le3$ and for some special families. We also obtain the conjecture of Hirasawa and Murasugi for these links: the constant part in the middle of the sequence is at most as long as the absolute value of the signature. Both statements are also claimed in a public draft of December 2026. Our proof is elementary. By a classical formula the polynomial can be read off from the trace of a product of $2\times2$ matrices, and the statement about these traces is proved by induction on the length of the product. Apart from the classical formula, and a known formula for the signature, the whole proof is given in the paper and has also been formalised in Lean~4.
\end{abstract}
\maketitle

\section{Introduction}

A sequence $a_0,\dots,a_d$ of integers with $a_k=a_{d-k}$ for all $k$ is called \emph{trapezoidal} if there is an integer $k_0$ with $0\le k_0\le d/2$ such that
\[
a_{k+1}-a_k>0\quad(0\le k<k_0),\qquad a_{k+1}-a_k=0\quad(k_0\le k<d/2).
\]
So the sequence rises strictly for $k_0$ steps, is constant up to the centre, and is continued by symmetry. A non-zero Laurent polynomial is trapezoidal if the absolute values of its coefficients, from the lowest to the highest non-zero one, form a trapezoidal sequence. For example $(1,3,1)$ and $(1,2,2,1)$ are trapezoidal, $(1,1,2,1,1)$ and $(1,2,1,2,1)$ are not.

\begin{conj}[{\cite{Fox}}]
The Alexander polynomial of a non-split alternating link is trapezoidal.
\end{conj}
\noindent Fox posed it for knots; we use the version for links, as in \cite[Conjecture 1.1]{AJK}.

Let $\s_1,\s_2$ be the standard generators of the braid group $B_3$. In this paper an \emph{alternating closed 3-braid} is the closure of
\[
\beta=\s_1^{a_1}\s_2^{-b_1}\s_1^{a_2}\s_2^{-b_2}\cdots\s_1^{a_m}\s_2^{-b_m},\qquad m\ge1,\ \text{all }a_i\ge1,\ \text{all }b_i\ge1,
\]
with the three strands oriented in parallel. It is a knot or a link with two or three components.

\begin{mainthm}
The one-variable Alexander polynomial of every alternating closed 3-braid is trapezoidal.
\end{mainthm}

Hirasawa and Murasugi proposed the following stronger form of Fox's conjecture (\cite[Conjecture 5.11]{HM}, for knots; Stoimenow had suspected the inequality for knots before, see \cite[Remark 9.3]{St}; for links see \cite[Conjecture 1.2]{AJK}, \cite[Conjecture 1.3]{CFHKT}): for an alternating link with signature $\s$, the constant part of the coefficient sequence, which has $d-2k_0$ steps in the notation above, satisfies
\begin{equation}\label{HM}
\Bigl\lfloor\frac{d-2k_0+1}2\Bigr\rfloor\le\Bigl\lfloor\frac{\abs\s+1}2\Bigr\rfloor .
\end{equation}

\begin{platthm}
Let $c_0,\dots,c_d$ be the absolute values of the coefficients of the Alexander polynomial of the closure of $\beta$, from the lowest to the highest non-zero one. Let $p=\sum a_i$ and $q=\sum b_i$ be the sums of the exponents of $\beta$. Then $d=p+q-2$, and
\[
c_0<c_1<\dots<c_{\min(p,q)-1}.
\]
Hence the constant part has $d-2k_0\le\abs{p-q}$ steps. The number $\abs{p-q}$ is the absolute value of the signature, so \eqref{HM} holds for all alternating closed 3-braids.
\end{platthm}

\begin{rem}
These links are not all alternating links of braid index 3. The knot $5_2$ is alternating and has braid index 3, but it is not an alternating closed 3-braid: if both generators occur at least twice in $\beta$, the diagram is alternating, and it is reduced, since a crossing can be nugatory only if its generator occurs exactly once in $\beta$; so by the theorem of Kauffman, Murasugi and Thistlethwaite (see \cite[Chapter 5]{Li}) $\beta$ would have 5 letters, and then its permutation is odd and the closure is not a knot; if one generator occurs only once, the closure is a torus link $T(2,k)$.
\end{rem}

\subsection*{Known cases}
Fox's conjecture is open in general. For the cases in which it is known we refer to the introductions of \cite{AJK} and \cite{CFHKT}. Among them are the following results that cover some alternating closed 3-braids. Alrefai and Chbili \cite{AC} proved the conjecture for $m\le3$. Stoimenow \cite[Theorems 9.5 and 9.6]{St} proved it for all alternating knots of genus at most 4 and for all alternating links with $n$ components whose Alexander polynomial has span at most $9-n$. For the closure of $\beta$ the span is $\sum a_i+\sum b_i-2$ (Section \ref{sec:burau}), so this covers the finitely many $\beta$ for which $\sum a_i+\sum b_i+n\le11$, where $n$ is the number of components of the closure. AlSukaiti and Chbili \cite{ASC} proved it for the closures of $(\s_1\s_2^{-1})^k$; these are the Turk's head links on three strands, and the conjecture for the Turk's head links on any number of strands is proved in our note \cite{S2} and in the preprint \cite{DRSS}. Nasser, Mayassi and Chbili \cite{NMC} treat two one-parameter families of generalised weaving links on three and four strands. Azarpendar, Juh\'asz and K\'alm\'an \cite[Corollary 2.12]{AJK} proved it if $a_1\ge\sum_{i\ge2}a_i+\sum_{j}b_j+6$; for all alternating closed 3-braids they obtain weaker inequalities between consecutive coefficients. The standard diagram of the closure of $\beta$ is a diagrammatic Murasugi sum of the diagrams of two torus links, $T(2,\sum a_i)$ and $T(2,-\sum b_i)$, along the middle one of its three Seifert circles. The length of such a sum is the number of maximal runs of crossings of the first summand that one meets along the circle (\cite{AJK}, \cite[Terminology 3.1]{CFHKT}); here it is $m$. For diagrammatic Murasugi sums of special alternating links in which all lengths are at most 2 the conjecture is a theorem of \cite{AJK}, with a complete proof in \cite{MSV} (see Section 1 there) and another one in \cite{CFHKT}. A stronger property is log-concavity, $c_i^2\ge c_{i-1}c_{i+1}$ for $0<i<d$; a trapezoidal sequence need not have it. Stoimenow proves his two theorems in this stronger form. For $m=2$ log-concavity is claimed in the preprint \cite{Er}, which we have not checked. We do not prove log-concavity here.

The Main Theorem and the inequality \eqref{HM} for all alternating closed 3-braids are also claimed in the draft \cite{In}, which in addition claims an exact formula for the length of the constant part. The draft is dated 12 December 2026, and its repository was created on 16 December 2026; its author is given only by a user name. Our first proof of the Main Theorem \cite{S1} was published on Zenodo on 14 December 2026. We found the draft on 29 December 2026, after the proofs below were finished. It starts from the same trace formula as our proof (Section~\ref{sec:burau}) and then proceeds differently: it expands the polynomials in the characters of $\mathfrak{sl}_2$ and merges neighbouring blocks. We have not checked it in detail; its formula for the constant part agrees with our computation for all $\beta$ with $\sum a_i+\sum b_i\le16$. A second draft in the same repository, with the same date, claims the Main Theorem again.

The inequality \eqref{HM} was known for $m\le3$ (\cite{AC}; see \cite[Section 3.1]{AJK}), for $a_1\ge\sum_{i\ge2}a_i+\sum_jb_j+6$ \cite[Theorem 3.9]{AJK} and for the diagrammatic Murasugi sums of special alternating links in which all lengths are at most 2 \cite[Corollary 3.12]{AJK}. For alternating knots of genus at most 4 Stoimenow \cite[Remark 9.3]{St} reduces it to finitely many generating diagrams and reports that he tested these. For $m=2$ it is also claimed in \cite{Er}, and for all $m$ in \cite{In}.

We gave a first, longer proof of the Main Theorem in \cite{S1}, by means of rank sequences of fence posets. The proof below is a different one and does not use it.

\subsection*{The proof}
Up to sign, a power of $t$ and a change of the variable, the reduced Burau matrix of $\beta$ is a product $N(w)$ of the matrices
\[
M_P=\mat t101,\qquad M_Q=\mat t0t1
\]
along a word $w$ in two letters $P,Q$, and the Main Theorem becomes a statement on the polynomial $\De(w)$ with $(1-t+t^2)\De(w)=\tr N(w)-t^p-t^q$, where $p$ and $q$ are the numbers of letters $P$ and $Q$ (Section~\ref{sec:burau}). We show the recursion
\[
\De(PQu)=t\,\De(u)+E(u),
\]
in which the ascents of $E(u)$ are differences of two coefficients of one entry of $N(u)$ (Section~\ref{sec:rec}). What is needed about these differences is that they are non-negative, and that they stay zero towards the centre once they are zero. This is the property $\KK$ of Section~\ref{sec:K}. It is proved in Section~\ref{sec:KR} by induction on the length of the word. The Plateau Theorem follows from the same recursion by a short induction (Section~\ref{sec:plateau}).

\subsection*{What is known about the ingredients}
The matrices $M_P,M_Q$ (up to a power of $t$) and their relation to the Burau representation are in \cite[(2.1) and Proposition 10]{MOV}. The trace of $N(w)$ is the rank polynomial of a circular fence poset \cite[Proposition 5.5]{KO}; its symmetry (here Corollary~\ref{cor:sym}) follows from \cite[Theorem 3]{LMG}, since the constant term and the coefficient of $t^{\abs w}$ in the trace are non-zero; see also \cite[Theorem 5.1]{KR}. The polynomials $R(w)$ of Section~\ref{sec:id} are the rank polynomials of fence posets, and the inequalities (K1) of Section~\ref{sec:K} for $R(w)$ and $M=\abs w$ are due to Kantarci O\u{g}uz and Ravichandran: they are the inequalities (ineqA) in the proof of \cite[Theorem 1.3]{KR}. We include a proof, because we need them together with the statement (K2) on equality, for which we have not found a reference. Unimodality of the traces, with a list of exceptions, is \cite[Theorem 5.1]{KOR}; we do not see how to deduce the Main Theorem directly from it, since one has to subtract $t^p+t^q$, to divide by $1-t+t^2$, and to control equality. Nasser, Mayassi and Chbili \cite[Section 5]{NMC} propose an induction on the number of blocks: when a block is appended to $\beta$, they write the new Alexander polynomial as the sum of the old one, suitably normalised, and a second polynomial, and they ask for the second polynomial to be trapezoidal with the same centre. They treat two examples and do not prove it in general. The recursion for $\De(w)$ above has the same additive form; for a block $\s_1\s_2^{-1}$ it is the same decomposition, up to normalisation. Here $E(u)$ is expressed by entries of $N(u)$ and $N(u^*)$, where $u^*$ is $u$ with $P$ and $Q$ exchanged, and what is needed about its ascents follows from the property $\KK$ of the entry $A(u)$ in row 1 and column 1 of $N(u)$. We have not found this expression for $E(u)$ in the literature.

\subsection*{Formalisation}
Apart from the cited formula \eqref{birman} and the cited formula for the signature in Section~\ref{sec:plateau}, the proofs of both theorems have been formalised in Lean~4; see Section~\ref{sec:lean}.

\subsection*{Conventions}
For a Laurent polynomial $f$ in $t$ and any integer $i$ we write $f_i$ for the coefficient of $t^i$, which may be $0$; so $(t^sf)_i=f_{i-s}$. We put $[a]=1+t+\dots+t^{a-1}$ for $a\ge1$ and $[0]=0$. By $f\doteq g$ we mean $f=\pm t^kg$ for some integer $k$. $I$ is the $2\times2$ identity matrix.

\subsection*{The cited formula}
The reduced Burau matrices are
\[
S(\s_1)=\mat{-t}101,\qquad S(\s_2)=\mat10t{-t},
\]
and $S(\beta)$ is the product of the matrices of the letters of $\beta$, in the same order. It is a classical fact (for a proof see Birman's book, \cite[Theorem 3.11, formula (3-28)]{Bi}; for links see footnote 7 there, p.~120) that the one-variable Alexander polynomial $\nabla$ of the closure of $\beta\in B_3$ satisfies
\begin{equation}\label{birman}
(1+t+t^2)\,\nabla(t)\doteq\det(S(\beta)-I).
\end{equation}
The conventions for the matrices differ in the literature by transposition and by $t\leftrightarrow1/t$. This does not matter here: up to $\doteq$, $\nabla$ does not change under $t\mapsto1/t$, nor if all orientations of the link are reversed; and if both matrices are transposed, the product along $\beta$ becomes the transpose of $S$ of the word $\beta$ read backwards, whose closure is the closure of $\beta$ with all orientations reversed.

So the Main Theorem follows from the following statement, which is proved in Sections \ref{sec:burau} to~\ref{sec:end}.

\begin{Thm}\label{T1}
Let $\beta=\s_1^{a_1}\s_2^{-b_1}\cdots\s_1^{a_m}\s_2^{-b_m}$ with $m\ge1$ and all $a_i,b_i\ge1$. Then every Laurent polynomial $\nabla$ with integer coefficients that satisfies \eqref{birman} is trapezoidal.
\end{Thm}

\section{From the Burau matrix to the polynomial $\De(w)$}\label{sec:burau}

A \emph{word} $w$ is a finite sequence of letters $P$ and $Q$; the empty word $\varnothing$ is allowed. Let $\abs w$ be its length and $p=p(w)$, $q=q(w)$ the numbers of letters $P$ and $Q$, so $\abs w=p+q$. Let $N(w)$ be the product of the matrices $M_P,M_Q$ along $w$, in the order of the word, $N(\varnothing)=I$, and $T(w)=\tr N(w)$. Since $\det M_P=\det M_Q=t$,
\begin{equation}\label{det}
\det N(w)=t^{p+q}.
\end{equation}
To the braid $\beta$ belongs the word $w=P^{a_1}Q^{b_1}\cdots P^{a_m}Q^{b_m}$. It contains both letters. We have
\[
M_P(-t)=S(\s_1),\qquad M_Q(-t)=\mat{-t}0{-t}1=(-t)\mat101{-t^{-1}}=(-t)\,S(\s_2)^{-1},
\]
and the word has $q$ letters $Q$, so
\begin{equation}\label{SN}
S(\beta)=(-t)^{-q}\,N(w)(-t).
\end{equation}
For a $2\times2$ matrix $M$ and a scalar $s$ we have $\det(sM-I)=s^2\det M-s\tr M+1$. With $s=(-t)^{-q}$ and $M=N(w)(-t)$, whose determinant is $(-t)^{p+q}$ by \eqref{det}, this gives
\begin{equation}\label{detS}
\det(S(\beta)-I)=(-t)^{p-q}-(-t)^{-q}\,T(w)(-t)+1=-(-t)^{-q}\bigl(T(w)(-t)-(-t)^p-(-t)^q\bigr).
\end{equation}

\begin{Prop}\label{P2}
For every word $w$ there is exactly one polynomial $\De(w)$ with integer coefficients such that
\begin{equation}\label{Delta}
(1-t+t^2)\,\De(w)=T(w)-t^p-t^q .
\end{equation}
If $w$ contains both letters and $d=\abs w-2$, then $\De(w)_i=0$ for $i<0$ and for $i>d$, all coefficients of $\De(w)$ are $\ge0$, $\De(w)_0>0$, $\De(w)_d>0$, and $\De(w)_0,\dots,\De(w)_d$ is a trapezoidal sequence.
\end{Prop}

There is at most one such polynomial, since $\Z[t]$ has no zero divisors. The rest is proved in Sections \ref{sec:id} to~\ref{sec:end}.

\begin{proof}[Proof of Theorem \ref{T1} from Proposition \ref{P2}]
Replace $t$ by $-t$ in \eqref{Delta} and insert the result in \eqref{detS}:
\begin{equation}\label{detDelta}
\det(S(\beta)-I)=-(-t)^{-q}(1+t+t^2)\,\De(w)(-t).
\end{equation}
If $\nabla$ satisfies \eqref{birman}, then $(1+t+t^2)\nabla=\varepsilon t^k(1+t+t^2)\De(w)(-t)$ with a sign $\varepsilon$ and an integer $k$. The ring of Laurent polynomials has no zero divisors, so $\nabla=\varepsilon t^k\De(w)(-t)$, that is $\nabla_{k+j}=\varepsilon(-1)^j\De(w)_j$ for all $j$. Since $\De(w)_j\ge0$, the absolute value of $\nabla_{k+j}$ is $\De(w)_j$, and Proposition \ref{P2} says that $\nabla$ is trapezoidal.
\end{proof}

\section{Identities for the matrices $N(w)$}\label{sec:id}

Write
\[
N(w)=\mat{A(w)}{B(w)}{C(w)}{D(w)} .
\]
Multiplication by $M_P$ or $M_Q$ from the left gives
\begin{equation}\label{left}
\begin{aligned}
A(Pu)&=tA(u)+C(u),&\quad B(Pu)&=tB(u)+D(u),\\
C(Pu)&=C(u),& D(Pu)&=D(u),\\
A(Qu)&=tA(u),& B(Qu)&=tB(u),\\
C(Qu)&=tA(u)+C(u),& D(Qu)&=tB(u)+D(u),
\end{aligned}
\end{equation}
and multiplication from the right gives
\begin{equation}\label{right}
A(uP)=tA(u),\qquad A(uQ)=t\,(A(u)+B(u)).
\end{equation}
By \eqref{left} and induction on $\abs w$, all coefficients of the four entries are $\ge0$, and all four entries have degree at most $\abs w$. Moreover
\begin{equation}\label{top}
A(w)_{\abs w}=1 .
\end{equation}
Indeed $A(\varnothing)=1$, and with $n=\abs u$ we have $A(Qu)_{n+1}=A(u)_n$ and $A(Pu)_{n+1}=A(u)_n+C(u)_{n+1}=A(u)_n$, because $C(u)$ has degree at most $n$.

Let $w^*$ be the word $w$ with $P$ and $Q$ exchanged. So $\abs{w^*}=\abs w$ and $(w^*)^*=w$.

\begin{lem}\label{lem:rev}
With $L=\abs w$, for all integers $i$,
\begin{equation}\label{rev}
\begin{aligned}
A(w^*)_i&=D(w)_{L-i},&\quad B(w^*)_i&=C(w)_{L-i},\\
C(w^*)_i&=B(w)_{L-i},& D(w^*)_i&=A(w)_{L-i}.
\end{aligned}
\end{equation}
\end{lem}
\begin{proof}
Let $J=\mat0110$. Then $J^2=I$ and $J\mat abcdJ=\mat dcba$. We compute
\[
t\,M_P(1/t)=\mat1t0t=JM_QJ,\qquad t\,M_Q(1/t)=\mat101t=JM_PJ .
\]
Multiplication along $w^*$ gives $t^LN(w^*)(1/t)=JN(w)J$. Replacing $t$ by $1/t$ we get
\[
N(w^*)(t)=t^L\,J\,N(w)(1/t)\,J ,
\]
and the coefficient of $t^i$ in $t^Lf(1/t)$ is $f_{L-i}$.
\end{proof}

\begin{lem}\label{lem:Y}
Let $A,B,C,D$ be the entries of $N(w)$ and $A^*,B^*,C^*,D^*$ those of $N(w^*)$. Then $T(w^*)=T(w)$ and
\begin{align}
(t-1)A+C&=(t-1)A^*+tB^*,\label{Y1}\\
D-A^*&=(1-t)(B+B^*).\label{Y2}
\end{align}
\end{lem}
\begin{proof}
Let $Y=\mat{t-1}1t{1-t}$. Then
\[
YM_P=\mat{t^2-t}t{t^2}1=M_QY,\qquad YM_Q=\mat{t^2}1t{1-t}=M_PY .
\]
So $Y$ can be moved through a product letter by letter, and $YN(w)=N(w^*)Y$. The entry in row 1, column 1 of this equation is \eqref{Y1}. The entry in row 1, column 2 is $(t-1)B+D=A^*+(1-t)B^*$, which is \eqref{Y2}. Finally $\det Y=-(1-t)^2-t=-(1-t+t^2)\ne0$, so $N(w)$ and $N(w^*)$ are conjugate over the field of rational functions and have the same trace.
\end{proof}

\begin{cor}\label{cor:sym}
For every word $w$ and every integer $i$,
\begin{equation}\label{sym}
T(w)_i=T(w)_{\abs w-i}.
\end{equation}
\end{cor}
\begin{proof}
By \eqref{rev}, $T(w)_i=T(w^*)_i=A(w^*)_i+D(w^*)_i=D(w)_{\abs w-i}+A(w)_{\abs w-i}$.
\end{proof}

Put
\begin{equation}\label{UWR}
U(w)=A(w)+B(w),\qquad W(w)=C(w)+D(w),\qquad R(w)=t\,U(w)+W(w).
\end{equation}
By \eqref{left},
\begin{gather}
U(Pu)=R(u),\quad U(Qu)=tU(u),\quad W(Pu)=W(u),\quad W(Qu)=R(u),\label{UW}\\
R(Pu)=tR(u)+W(u),\qquad R(Qu)=R(u)+t^2U(u).\label{Rrec}
\end{gather}

\begin{lem}\label{lem:Rpos}
Let $L=\abs w$. Then $R(w)_i>0$ for $0\le i\le L+1$, and $R(w)_i=0$ for $i<0$ and for $i>L+1$.
\end{lem}
\begin{proof}
$U(w)$ and $W(w)$ have degree at most $L$, so $R(w)$ has degree at most $L+1$. This is the second statement. The first one is proved by induction on $L$ together with $U(w)_L>0$ and $W(w)_0>0$. For the empty word $U=W=1$ and $R=1+t$. Let the three statements hold for $u$, and let $n=\abs u$. All coefficients are $\ge0$.

Let $w=Pu$. Then $U(w)_{n+1}=R(u)_{n+1}>0$ and $W(w)_0=W(u)_0>0$. By \eqref{Rrec}, $R(w)_i=R(u)_{i-1}+W(u)_i$, which is positive for $1\le i\le n+2$ because of the first term, and for $i=0$ because of the second.

Let $w=Qu$. Then $U(w)_{n+1}=U(u)_n>0$ and $W(w)_0=R(u)_0>0$. By \eqref{Rrec}, $R(w)_i=R(u)_i+U(u)_{i-2}$, which is positive for $0\le i\le n+1$ because of the first term, and for $i=n+2$ because of the second.
\end{proof}

\begin{lem}\label{lem:formulas}
For all words $w,u$ and all $a\ge0$,
\begin{align}
T(QPw)&=t\,R(w)+D(w),\label{TQP}\\
T(PQu)&=(t^2+t)A(u)+C(u)+tB(u)+D(u),\label{TPQ}\\
R(P^a)&=[a+2],\label{RPa}\\
R(P^aQu)&=[a+1]\,R(u)+t^{a+2}\,U(u).\label{RPaQ}
\end{align}
\end{lem}
\begin{proof}
The trace of $\mat xyzv N(w)$ is $xA+yC+zB+vD$. With $M_QM_P=\mat{t^2}t{t^2}{t+1}$ we get $T(QPw)=t^2A+tC+t^2B+(t+1)D=t(tA+tB+C+D)+D$, which is \eqref{TQP}. With $M_PM_Q=\mat{t^2+t}1t1$ we get \eqref{TPQ}.

For every word $v$ and $a\ge0$ we have $W(P^av)=W(v)$ and $U(P^av)=t^aU(v)+[a]W(v)$, by induction on $a$ from \eqref{UW}; the step is $U(P^{a+1}v)=R(P^av)=t\,U(P^av)+W(P^av)=t^{a+1}U(v)+(t[a]+1)W(v)$ and $t[a]+1=[a+1]$. This also shows $R(P^av)=t^{a+1}U(v)+[a+1]W(v)$. For $v=\varnothing$ this is $t^{a+1}+[a+1]=[a+2]$. For $v=Qu$ it is $t^{a+1}\,t\,U(u)+[a+1]R(u)$.
\end{proof}

\section{The property $\KK$}\label{sec:K}

In this section $f,g$ are functions $\Z\to\Z$, $i\mapsto f_i$. A polynomial is regarded as the function of its coefficients.

\begin{defn}
Let $n,M$ be integers. $\KK(f,n,M)$ is the conjunction of the following two statements.
\begin{itemize}
\item[(K1)] For every integer $i$ with $2i<M$: $f_i\le f_{M-i}$.
\item[(K2)] For every integer $i$ with $2i+2\le M$ and $M-i\le n$: if $f_i=f_{M-i}$, then $f_{i+1}=f_{M-i-1}$.
\end{itemize}
\end{defn}

In words: in every pair of different indices with sum $M$ the larger index has the larger or an equal value, and once such a pair has equal values, the next pair towards the centre $M/2$ has equal values too. Negative $i$ are allowed, and $M$ may be negative.

\begin{lem}[Shift]\label{lem:shift}
If $\KK(f,n,M)$ and $g_i=f_{i-s}$ for all $i$, then $\KK(g,n+s,M+2s)$.
\end{lem}
\begin{proof}
The pair $(i,M+2s-i)$ of $g$ is the pair $(i-s,M-(i-s))$ of $f$. The conditions correspond: $2i<M+2s$ means $2(i-s)<M$, $2i+2\le M+2s$ means $2(i-s)+2\le M$, and $M+2s-i\le n+s$ means $M-(i-s)\le n$.
\end{proof}

In particular, for a polynomial $f$, $\KK(f,n,M-2)$ implies $\KK(tf,n+1,M)$.

\begin{lem}[Sum]\label{lem:sum}
If $\KK(f,n,M)$ and $\KK(g,n,M)$, then $\KK(f+g,n,M)$.
\end{lem}
\begin{proof}
(K1) is clear. For (K2) let $f_i+g_i=f_{M-i}+g_{M-i}$. Since $2i<M$, (K1) gives $f_i=f_{M-i}$ and $g_i=g_{M-i}$. Apply (K2) to $f$ and to $g$ and add.
\end{proof}

\begin{lem}[Intervals]\label{lem:int}
Let $n\ge0$ and $M\le n-1$. Then $\KK([n+1],n,M)$. In particular $\KK(1,0,M)$ for $M\le-1$.
\end{lem}
\begin{proof}
Here $f_i=1$ for $0\le i\le n$ and $f_i=0$ otherwise.

(K1): let $2i<M$ and $f_i=1$. Then $0\le i<M-i\le M\le n$, so $f_{M-i}=1$.

(K2): let $2i+2\le M$, $M-i\le n$ and $f_i=f_{M-i}$. If $i\ge0$, then $0\le i+1\le M-i-1\le n$, and $f_{i+1}=f_{M-i-1}=1$. If $i<0$, then $f_{M-i}=f_i=0$, and $M-i\le n$ implies $M-i<0$. So $M-i-1<0$; and $2i+2\le M<i$ gives $i<-2$, so $i+1<0$. Hence $f_{i+1}=f_{M-i-1}=0$.
\end{proof}

\begin{lem}[Window]\label{lem:window}
If $\KK(g,n,M)$ and $a\ge0$, then $\KK([a+1]g,\,n+a,\,M+a)$. Here $([a+1]g)_i=g_i+g_{i-1}+\dots+g_{i-a}$.
\end{lem}
\begin{proof}
Write $f=[a+1]g$, $G(x)=g_{M-x}-g_x$ and $F(i)=f_{M+a-i}-f_i$. In $f_{M+a-i}=\sum_{j=0}^ag_{M+a-i-j}$ put $x=i-a+j$; then $M+a-i-j=M-x$, and $x$ runs from $i-a$ to $i$. So
\begin{equation}\label{win1}
F(i)=\sum_{x=i-a}^{i}G(x).
\end{equation}
We have $G(M-x)=-G(x)$. Let $2i<M+a$ and $e(i)=\min(i,M-i-1)$. Then
\begin{equation}\label{win2}
F(i)=\sum_{x=i-a}^{e(i)}G(x),\qquad\text{and }2x<M\text{ for all }x\le e(i).
\end{equation}
If $2i<M$, then $e(i)=i$, and \eqref{win2} is \eqref{win1}. If $2i\ge M$, then $e(i)=M-i-1$. The terms of \eqref{win1} with $M-i\le x\le i$ cancel in pairs $x,M-x$, and a middle term $x=M-x$ is $0$; these terms do belong to \eqref{win1}, and the sum in \eqref{win2} is not empty, because $M-i\ge i-a+1$. Moreover $2e(i)=2M-2i-2<M$.

(K1) for $f$: by (K1) for $g$ all terms of \eqref{win2} are $\ge0$, so $F(i)\ge0$.

(K2) for $f$: let $2i+2\le M+a$, $M+a-i\le n+a$ (that is $M-i\le n$) and $F(i)=0$. We have to show $F(i+1)=0$. If $2(i+1)=M+a$, then $F(i+1)=0$ by definition. Otherwise $2(i+1)<M+a$, and \eqref{win2} holds for $i$ and for $i+1$. All terms of \eqref{win2} for $i$ are $\ge0$ and their sum is $0$, so $G(x)=0$ for $i-a\le x\le e(i)$. The sum for $i+1$ runs over $i+1-a\le x\le e(i+1)$. If $e(i+1)\le e(i)$, all its terms are $0$. Otherwise $e(i)=i$ and $e(i+1)=i+1$, and only the term $x=i+1$ is new. In this case $i+1\le M-i-2$, so $2i+2<M$; also $M-i\le n$ and $G(i)=0$. So (K2) for $g$ gives $G(i+1)=0$, and $F(i+1)=0$.
\end{proof}

\section{The property $\KK$ for $R(w)$ and $A(w)$}\label{sec:KR}

\begin{thm}\label{thm:KR}
Let $w$ be a word, $L=\abs w$ and $M\le L$. Then $\KK(R(w),L+1,M)$.
\end{thm}

\begin{cor}\label{cor:KA}
Let $u$ be a word and $M\le\abs u-1$. Then $\KK(A(u),\abs u,M)$.
\end{cor}

Both are proved together. For an integer $m\ge0$ let $H(m)$ be the statement that Theorem \ref{thm:KR} holds for all words of length less than $m$. $H(0)$ is empty.

\begin{lem}\label{lem:KU}
Assume $H(m)$. If $\abs u\le m$ and $M\le\abs u-1$, then $\KK(U(u),\abs u,M)$.
\end{lem}
\begin{proof}
Induction on $\abs u$. For the empty word $U=1$, and Lemma \ref{lem:int} applies.

Let $u=Qv$. Then $U(u)=t\,U(v)$ by \eqref{UW}. Since $M-2\le\abs v-1$, we have $\KK(U(v),\abs v,M-2)$ by induction, and a shift by $1$ gives $\KK(U(u),\abs v+1,M)$.

Let $u=Pv$. Then $U(u)=R(v)$, $\abs v<m$ and $M\le\abs v$, so $H(m)$ gives $\KK(R(v),\abs v+1,M)$.
\end{proof}

\begin{lem}\label{lem:KA}
Assume $H(m)$. If $\abs u\le m+1$ and $M\le\abs u-1$, then $\KK(A(u),\abs u,M)$.
\end{lem}
\begin{proof}
\emph{Step 1: $u=Pv$, with $\abs v\le m$ and $M\le\abs v$.} Induction on $\abs v$, where we split off the last letter of $v$.

If $v=\varnothing$, then $A(P)=t$; Lemma \ref{lem:int} gives $\KK(1,0,M-2)$, and a shift by $1$ gives $\KK(t,1,M)$.

If $v=xQ$, then by \eqref{right} and \eqref{UW} $A(PxQ)=t\,(A(Px)+B(Px))=t\,U(Px)=t\,R(x)$. Since $\abs x<m$ and $M-2\le\abs x$, $H(m)$ gives $\KK(R(x),\abs x+1,M-2)$, and a shift by $1$ gives $\KK(A(u),\abs x+2,M)$, where $\abs x+2=\abs u$.

If $v=xP$, then $A(PxP)=t\,A(Px)$ by \eqref{right}. Since $M-2\le\abs x$, we have $\KK(A(Px),\abs x+1,M-2)$ by induction, and a shift by $1$ gives $\KK(A(u),\abs x+2,M)$.

\emph{Step 2: any $u$.} Induction on $\abs u$. For the empty word $A=1$, and Lemma \ref{lem:int} applies. The case $u=Pv$ is Step 1. If $u=Qv$, then $A(u)=t\,A(v)$; since $M-2\le\abs v-1$, we have $\KK(A(v),\abs v,M-2)$ by induction, and a shift by $1$ completes the proof.
\end{proof}

\begin{proof}[Proof of Theorem \ref{thm:KR}]
We show that $H(L)$ implies the statement for every word $w$ with $\abs w=L$. Then $H(L)$ implies $H(L+1)$, and all $H(m)$ hold.

\emph{Case $M=L$.} The word $QPw$ has length $L+2$, so \eqref{sym} with the index $i+1$ and \eqref{TQP} give
\[
R(w)_i+D(w)_{i+1}=R(w)_{L-i}+D(w)_{L+1-i}.
\]
By \eqref{rev}, $D(w)_{i+1}=A(w^*)_{L-1-i}$ and $D(w)_{L+1-i}=A(w^*)_{i-1}$. Hence, for every integer $i$,
\begin{equation}\label{key}
R(w)_{L-i}-R(w)_i=A(w^*)_{L-1-i}-A(w^*)_{i-1}.
\end{equation}
The two indices on the right have the sum $L-2$. Lemma \ref{lem:KA} with $m=L$ gives $\KK(A(w^*),L,L-2)$.

(K1): if $2i<L$, then $2(i-1)<L-2$, so the right-hand side of \eqref{key} is $\ge0$.

(K2): let $2i+2\le L$, $L-i\le L+1$ and $R(w)_i=R(w)_{L-i}$. Put $i'=i-1$. Then $A(w^*)_{i'}=A(w^*)_{(L-2)-i'}$ by \eqref{key}, $2i'+2\le L-2$, and $(L-2)-i'=L-1-i\le L$ since $i\ge-1$. So (K2) for $A(w^*)$ gives $A(w^*)_i=A(w^*)_{L-2-i}$, and \eqref{key} for $i+1$ gives $R(w)_{i+1}=R(w)_{L-i-1}$.

\emph{Case $M\le L-1$ and $w=P^L$.} Then $R(w)=[L+2]$ by \eqref{RPa}, and Lemma \ref{lem:int} with $n=L+1$ applies.

\emph{Case $M\le L-1$ and $w$ contains a letter $Q$.} Split $w$ at the first $Q$: $w=P^aQu$ with $a\ge0$ and $L=a+1+\abs u$. By \eqref{RPaQ}, $R(w)=[a+1]R(u)+t^{a+2}U(u)$.

Since $\abs u<L$ and $M-a\le L-1-a=\abs u$, $H(L)$ gives $\KK(R(u),\abs u+1,M-a)$. By Lemma \ref{lem:window}, $\KK([a+1]R(u),L,M)$.

Since $M-2(a+2)\le\abs u-a-4\le\abs u-1$, Lemma \ref{lem:KU} gives $\KK(U(u),\abs u,M-2(a+2))$. A shift by $a+2$ gives $\KK(t^{a+2}U(u),L+1,M)$. As (K2) for $n=L+1$ contains (K2) for $n=L$, also $\KK(t^{a+2}U(u),L,M)$ holds.

By Lemma \ref{lem:sum}, $\KK(R(w),L,M)$. For $\KK(R(w),L+1,M)$ only (K2) with $M-i=L+1$ is missing. Then $i=M-L-1<0$, so $R(w)_i=0$, while $R(w)_{M-i}=R(w)_{L+1}>0$ by Lemma \ref{lem:Rpos}. So the hypothesis of (K2) is not satisfied, and there is nothing to show.
\end{proof}

Corollary \ref{cor:KA} is Lemma \ref{lem:KA} with $m=\abs u$, since all $H(m)$ hold.

\section{The recursion for $\De(w)$}\label{sec:rec}

\begin{prop}\label{prop:rec}
For every word $w$, with $L=\abs w$, $p=p(w)$ and $q=q(w)$, there is a polynomial $\De=\De(w)$ with integer coefficients such that
\begin{itemize}
\item[(a)] $(1-t+t^2)\De=T(w)-t^p-t^q$;
\item[(b)] $\De_i=\De_{L-2-i}$ for all integers $i$;
\item[(c)] $\De_i\ge0$ for all $i$;
\item[(d)] $\De_{k-1}\le\De_k$ for all integers $k$ with $2k\le L-2$;
\item[(e)] if $k\ge0$, $2k+2\le L-2$ and $\De_{k-1}=\De_k$, then $\De_k=\De_{k+1}$;
\item[(f)] if $p>0$ and $q>0$, then $\De_0>0$.
\end{itemize}
\end{prop}

\subsection{Words with only one letter, and the empty word}\label{ss:one}
By induction on $a\ge0$, $N(P^a)=\mat{t^a}{[a]}01$, so $T(P^a)=t^a+1=t^p+t^q$, and $\De(P^a)=0$ has the properties (a) to (f).

\subsection{Two invariances}\label{ss:inv}
If (a) to (f) hold for a word with some polynomial $\De$, they hold with the same polynomial for every cyclic rotation of the word, since $T(xy)=T(yx)$ and $L,p,q$ do not change, and for $w^*$, since $T(w^*)=T(w)$ by Lemma \ref{lem:Y}, $L$ does not change, and (a) and (f) are symmetric in $p$ and $q$. In particular $\De(Q^a)=\De(P^a)=0$.

\subsection{The step}\label{ss:step}
Let $u$ be any word, $n=\abs u$, and let $\De(u)$ satisfy (a) to (f) for $u$. Write $A,B,C,D$ for the entries of $N(u)$ and $A^*,B^*,C^*,D^*$ for those of $N(u^*)$. Put
\begin{equation}\label{step}
E=A+B+B^*,\qquad \De(PQu)=t\,\De(u)+E .
\end{equation}
We verify (a) to (f) for the word $PQu$, which has length $n+2$.

\emph{(a)} By (a) for $u$ we need
\begin{equation}\label{need}
T(PQu)-t\,T(u)=(1-t+t^2)E .
\end{equation}
By \eqref{TPQ} the left-hand side is $t^2A+C+tB+(1-t)D$. Subtract $(1-t+t^2)A$; there remains $(t-1)A+C+tB+(1-t)D$. By \eqref{Y1} this is
\[
(t-1)A^*+tB^*+tB+(1-t)D=(1-t)(D-A^*)+t(B+B^*),
\]
and by \eqref{Y2} this is $\bigl((1-t)^2+t\bigr)(B+B^*)=(1-t+t^2)(B+B^*)$.

\emph{The ascents of $E$.} By \eqref{Y2}, $(1-t)E=(1-t)A+D-A^*$, and $A+D=A^*+D^*$ by Lemma \ref{lem:Y}. So $(1-t)E=D^*-tA$. Since $D^*_k=A_{n-k}$ by \eqref{rev},
\begin{equation}\label{asc}
E_k-E_{k-1}=A_{n-k}-A_{k-1}\qquad\text{for all integers }k .
\end{equation}

\emph{$E$ is symmetric:}
\begin{equation}\label{Esym}
E_i=E_{n-i}\qquad\text{for all integers }i .
\end{equation}
Put $F(i)=E_i-E_{n-i}$. By \eqref{asc} for $k=i$ and for $k=n+1-i$,
\[
F(i)-F(i-1)=(E_i-E_{i-1})+(E_{n+1-i}-E_{n-i})=(A_{n-i}-A_{i-1})+(A_{i-1}-A_{n-i})=0 .
\]
So $F$ is constant. For $i<0$ both $E_i$ and $E_{n-i}$ are $0$, because $E$ is a polynomial of degree at most $n$. So $F=0$.

\emph{(b)} The coefficient of $t^i$ in $t\De(u)+E$ is $\De(u)_{i-1}+E_i$. By (b) for $u$, $\De(u)_{i-1}=\De(u)_{(n-i)-1}$, and $E_i=E_{n-i}$. The sum is the coefficient of $t^{n-i}$, and $n=(n+2)-2$.

\emph{(c)} $\De(u)$, $A$, $B$ and $B^*$ have coefficients $\ge0$.

\emph{(d) and (e).} For all integers $k$, by \eqref{step} and \eqref{asc},
\begin{equation}\label{two}
\De(PQu)_k-\De(PQu)_{k-1}=\bigl(\De(u)_{k-1}-\De(u)_{k-2}\bigr)+\bigl(A_{n-k}-A_{k-1}\bigr).
\end{equation}
The indices $k-1$ and $n-k$ have the sum $n-1$, and Corollary \ref{cor:KA} gives $\KK(A,n,n-1)$.

(d) Let $2k\le n$. Then $2(k-1)\le n-2$, so the first bracket is $\ge0$ by (d) for $u$; and $2(k-1)<n-1$, so the second bracket is $\ge0$ by (K1).

(e) Let $k\ge0$, $2k+2\le n$, and let the left-hand side of \eqref{two} be $0$. By the proof of (d) both brackets are $0$. The case $k=0$ is impossible, since then the second bracket is $A_n-A_{-1}=1$ by \eqref{top}. So $k\ge1$. By (e) for $u$ and the index $k-1$, whose condition $2(k-1)+2\le n-2$ holds, $\De(u)_{k-1}=\De(u)_k$. By (K2) for $A$ and $i=k-1$, whose conditions $2k\le n-1$ and $n-k\le n$ hold, $A_k=A_{n-k-1}$. So both brackets of \eqref{two} for $k+1$ are $0$.

\emph{(f)} $\De(u)$, $E$ and $A$ are polynomials, so their coefficients with index $-1$ are $0$. Hence $\De(PQu)_0=\De(u)_{-1}+E_0=E_0-E_{-1}=A_n-A_{-1}=1$ by \eqref{asc} and \eqref{top}.

\subsection{Every word is covered}
\begin{proof}[Proof of Proposition \ref{prop:rec}]
Induction on $L$. If $w$ is empty or contains only one letter, use \ref{ss:one} and \ref{ss:inv}. Otherwise there are two different neighbouring letters in $w$, so $w=xPQy$ or $w=xQPy$ with words $x,y$, which may be empty. If $w=xPQy$, then $w$ is a cyclic rotation of $PQu$ with $u=yx$ and $\abs u=L-2$; use the induction hypothesis for $u$, then \ref{ss:step} and \ref{ss:inv}. If $w=xQPy$, then $w^*=x^*PQy^*$ is of the first kind; use \ref{ss:inv} once more.
\end{proof}

For example, $\De(PQ)=1$ (with $u=\varnothing$, $A=1$, $B=B^*=0$), and
\[
\De(PQPQ)=t\,\De(PQ)+A(PQ)+B(PQ)+B(QP)=t+(t^2+t)+1+t=1+3t+t^2 ,
\]
which belongs to the figure-eight knot.

\section{End of the proof}\label{sec:end}

\begin{proof}[Proof of Proposition \ref{P2}]
Existence is Proposition \ref{prop:rec} (a). Let $w$ contain both letters, $L=\abs w\ge2$, $d=L-2\ge0$, and write $d_k=\De(w)_k$. We have $d_i=0$ for $i<0$, since $\De(w)$ is a polynomial, and by (b) also for $i>d$. By (f) and (b), $d_0=d_d>0$. All $d_i$ are $\ge0$ by (c), and $d_k=d_{d-k}$ by (b).

Let $k_0$ be the smallest integer $k\ge0$ for which
\[
d\le2k+1\qquad\text{or}\qquad d_k=d_{k+1}.
\]
The largest integer $k$ with $2k\le d$ satisfies the first condition, so $k_0$ exists and $2k_0\le d$.

Let $0\le k<k_0$. Then neither condition holds for $k$. So $2k+2\le d$, and (d) for $k+1$ gives $d_k\le d_{k+1}$. Equality is excluded, so $d_{k+1}-d_k>0$.

Let $k_0\le k$ and $2k<d$. If $d=2k+1$, then $d_{k+1}=d_{d-k}=d_k$. Otherwise $2k+2\le d$. Then also $2k_0+2\le d$, so the first condition does not hold for $k_0$, and $d_{k_0}=d_{k_0+1}$. If $d_j=d_{j+1}$ and $2(j+1)+2\le d$, then (e) for the index $j+1$ gives $d_{j+1}=d_{j+2}$. Starting with $j=k_0$ we reach $d_k=d_{k+1}$.

So the sequence is trapezoidal.
\end{proof}

This proves Theorem \ref{T1} and, with the cited formula \eqref{birman}, the Main Theorem.

\section{The length of the constant part}\label{sec:plateau}

\begin{lem}\label{lem:rise}
Let $w$ be a word with $p>0$ letters $P$ and $q>0$ letters $Q$. Then
\[
\De(w)_{k-1}<\De(w)_k\qquad\text{for }0\le k\le\min(p,q)-1 .
\]
\end{lem}
\begin{proof}
Induction on $\abs w$. By \ref{ss:inv}, $\De(w)$ does not change under cyclic rotations of $w$. Since $w$ contains both letters, some cyclic rotation begins with $PQ$, so we may assume $w=PQu$. Let $n=\abs u$ and $\mu=\min(p(u),q(u))$. Then $\min(p,q)-1=\mu$ and $2\mu\le n$.

For $k=0$ the claim is $0<\De(w)_0$, which is (f) of Proposition \ref{prop:rec}.

Let $1\le k\le\mu$. Then $u$ contains both letters. In \eqref{two} the first bracket $\De(u)_{k-1}-\De(u)_{k-2}$ is $>0$ by the induction hypothesis for $u$, since $0\le k-1\le\mu-1$. The second bracket $A_{n-k}-A_{k-1}$ is $\ge0$ by (K1) for $\KK(A,n,n-1)$, which holds by Corollary \ref{cor:KA}; the condition $2(k-1)<n-1$ of (K1) is satisfied, since $2k\le2\mu\le n$.
\end{proof}

\begin{proof}[Proof of the Plateau Theorem]
Let $w$ be the word of $\beta$. It has $p$ letters $P$ and $q$ letters $Q$. By the proof of Theorem \ref{T1} and Proposition \ref{P2}, $d=p+q-2$ and $c_k=\De(w)_k$ for $0\le k\le d$. Lemma \ref{lem:rise} gives $c_0<c_1<\dots<c_{\min(p,q)-1}$. Since $c_{k_0}=c_{k_0+1}$ if $2k_0<d$, and $2(\min(p,q)-1)\le d$, we have $k_0\ge\min(p,q)-1$. So
\[
d-2k_0\le p+q-2\min(p,q)=\abs{p-q}.
\]
The signature of the closure of $\beta$ is $\pm(p-q)$, where the sign depends on the conventions \cite{Erl}, \cite[Lemma 3.8]{AJK}. This proves \eqref{HM}.
\end{proof}

The bound is attained: the closure of $\s_1^3\s_2^{-1}$ is a trefoil knot, with $(c_0,c_1,c_2)=(1,1,1)$, $k_0=0$ and $d-2k_0=2=\abs{p-q}$. If $p=q$, the sequence rises strictly up to the centre.

\section{The formal proof}\label{sec:lean}

The following statements have been proved in Lean~4 with the library Mathlib: Theorem \ref{T1}, together with the existence of a solution $\nabla$ of \eqref{birman} (\lean{Fox3.main}); Proposition \ref{P2} for the words that belong to braids $\beta$, with \eqref{Delta} in the equivalent form $\det(N(w)-t^qI)=-t^q(1-t+t^2)\De(w)$ (\lean{Fox3.main\_minus\_t}); Lemma \ref{lem:window} (\lean{Fox3.K.window\_general}); Theorem \ref{thm:KR} (\lean{Fox3.K\_all}); Corollary \ref{cor:KA} (\lean{Fox3.K\_entry}); Proposition \ref{prop:rec} (\lean{Fox3.good\_exists}); Lemma \ref{lem:rise} (\lean{Fox3.rise}); and, for every solution $\nabla$ of \eqref{birman}, the Plateau Theorem without the signature, that is $d=p+q-2$, the strict rise and $d-2k_0\le\abs{p-q}$ (\lean{Fox3.main\_rise}). The proofs use only the standard axioms \lean{propext}, \lean{Classical.choice} and \lean{Quot.sound} of Lean.

The two cited formulas are not formalised. So Lean proves that every solution of \eqref{birman} is trapezoidal and has the properties stated in the Plateau Theorem, except the one on the signature; that the Alexander polynomial is a solution, and that the signature is $\pm(p-q)$, is cited. What a reader has to trust, apart from Lean and the cited formulas, are the definitions and the two statements in one file of 74 lines, \lean{Defs.lean}. The project is part of the record \cite{S1} (version 2) and can be rebuilt with \lean{lake build}.


\begin{thebibliography}{KOR}
\bibitem[AC]{AC} M. E. Alrefai and N. Chbili, \emph{On Fox's trapezoidal conjecture for closed 3-braids}, Internat. J. Math. \textbf{32} (2021), no.~1, 2150002.
\bibitem[AJK]{AJK} S. Azarpendar, A. Juh\'asz and T. K\'alm\'an, \emph{On Fox's trapezoidal conjecture}, arXiv:2406.08662v1.
\bibitem[ASC]{ASC} M. E. AlSukaiti and N. Chbili, \emph{Alexander and Jones polynomials of weaving 3-braid links and Whitney rank polynomials of Lucas lattice}, arXiv:2303.11398v1.
\bibitem[Bi]{Bi} J. S. Birman, \emph{Braids, links, and mapping class groups}, Annals of Mathematics Studies \textbf{82}, Princeton University Press, 1974.
\bibitem[CFHKT]{CFHKT} D. Cimasoni, L. Ferretti, M. Harper, B.-M. Kohli and G. Tahar, \emph{On the Fox, Stoimenow and Hirasawa--Murasugi conjectures}, arXiv:2612.39215v1.
\bibitem[DRSS]{DRSS} A. Dwivedi, P. Ramadevi, A. Saha and P. Su\l kowski, \emph{Alexander polynomials for weaving links and proofs of Hoste, Fox and Takemura conjectures}, arXiv:2612.43680v1.
\bibitem[Er]{Er} L. Eriksson, \emph{Unconditional Stoimenow log-concavity and sharp Hirasawa--Murasugi plateau bounds for two-block alternating closed 3-braids, with twist-concentrated reductions}, preprint, Zenodo, 2026, \href{https://doi.org/10.5281/zenodo.24647841}{doi:10.5281/zenodo.24647841}.
\bibitem[Erl]{Erl} D. Erle, \emph{Calculation of the signature of a 3-braid link}, Kobe J. Math. \textbf{16} (1999), no.~2, 161--175.
\bibitem[Fox]{Fox} R. H. Fox, \emph{Some problems in knot theory}, in: Topology of 3-manifolds and related topics (Proc. Univ. of Georgia Institute, 1961), Prentice-Hall, 1962, pp. 168--176.
\bibitem[HM]{HM} M. Hirasawa and K. Murasugi, \emph{Various stabilities of the Alexander polynomials of knots and links}, arXiv:1307.1578v1.
\bibitem[In]{In} Instanton31 (user name), \emph{Trapezoidality and the exact Alexander plateau for alternating three-braid closures}, research draft of 12 December 2026, \url{https://github.com/Instanton31/fox-trapezoidal-conjecture}, repository created on 16 December 2026.
\bibitem[KO]{KO} E. Kantarci O\u{g}uz, \emph{Oriented posets, rank matrices and q-deformed Markov numbers}, arXiv:2206.05517v3.
\bibitem[KOR]{KOR} E. Kantarci O\u{g}uz, C. Y. \"Ozel and M. Ravichandran, \emph{Chainlink polytopes and Ehrhart-equivalence}, arXiv:2211.08382v1.
\bibitem[KR]{KR} E. Kantarci O\u{g}uz and M. Ravichandran, \emph{Rank polynomials of fence posets are unimodal}, Discrete Math. \textbf{346} (2023), no.~2, 113218; we refer to arXiv:2112.00518v1.
\bibitem[Li]{Li} W. B. R. Lickorish, \emph{An introduction to knot theory}, Graduate Texts in Mathematics \textbf{175}, Springer, 1997.
\bibitem[LMG]{LMG} L. Leclere and S. Morier-Genoud, \emph{$q$-deformations in the modular group and of the real quadratic irrational numbers}, Adv. in Appl. Math. \textbf{130} (2021), 102223; we refer to arXiv:2101.02953v1.
\bibitem[MOV]{MOV} S. Morier-Genoud, V. Ovsienko and A. Veselov, \emph{Burau representation of braid groups and q-rationals}, arXiv:2309.04240v1.
\bibitem[MSV]{MSV} K. M\'esz\'aros, M. Sherman-Bennett and A. Vidinas, \emph{A dimer view on Fox's trapezoidal conjecture}, arXiv:2512.02314v5.
\bibitem[NMC]{NMC} M. N. Nasser, T. I. Mayassi and N. Chbili, \emph{Attacks on Fox's trapezoidal conjecture}, Vietnam J. Math. (2026), \href{https://doi.org/10.1007/s10013-026-00803-z}{doi:10.1007/s10013-026-00803-z}.
\bibitem[S1]{S1} W. A. Stanggassinger, \emph{Fox's trapezoidal conjecture holds for every alternating closed 3-braid}, Zenodo, 2026, \href{https://doi.org/10.5281/zenodo.25188557}{doi:10.5281/zenodo.25188557}.
\bibitem[S2]{S2} W. A. Stanggassinger, \emph{Four problems from the survey on Turk's head knots: the slice genus (Problem S), Fox's trapezoidal conjecture (Problem G), double branched covers (Problem K) and Conjecture S}, Zenodo, 2026, \href{https://doi.org/10.5281/zenodo.25153810}{doi:10.5281/zenodo.25153810}.
\bibitem[St]{St} A. Stoimenow, \emph{Diagram genus, generators, and applications}, Monographs and Research Notes in Mathematics, CRC Press, 2016; theorem numbers refer to \href{https://arxiv.org/abs/1101.3390v1}{arXiv:1101.3390v1}.
\end{thebibliography}
\end{document}